\documentclass[11pt,a4paper]{article}
\usepackage[T1]{fontenc}
\usepackage[utf8]{inputenc}
\usepackage[margin=2.6cm]{geometry}
\usepackage{amsmath,amssymb,amsthm}
\usepackage{microtype}
\usepackage[colorlinks=true,linkcolor=blue,citecolor=blue,urlcolor=blue]{hyperref}
\allowdisplaybreaks[2]
\numberwithin{equation}{section}
\newtheorem{theorem}{Theorem}[section]
\newtheorem{lemma}[theorem]{Lemma}
\newtheorem{proposition}[theorem]{Proposition}
\newtheorem{corollary}[theorem]{Corollary}
\theoremstyle{remark}
\newtheorem{remark}[theorem]{Remark}
\newcommand{\R}{\mathbb R}
\newcommand{\dd}{\,\mathrm d}
\newcommand{\OO}{O}
\newcommand{\oo}{o}
\DeclareMathOperator{\diver}{div}
\DeclareMathOperator{\tr}{tr}
\DeclareMathOperator*{\esssup}{ess\,sup}
\hypersetup{pdftitle={The Asymptotic Behavior of Solutions to Stationary Navier-Stokes Equations in Higher Dimensions When the Velocity at Infinity Is Nonzero},pdfauthor={Tong Dong and Wei Luo}}

\title{The Asymptotic Behavior of Solutions to Stationary
Navier--Stokes Equations in Higher Dimensions with Nonzero Far Field}
\author{Tong Dong$^1$\thanks{E-mail: \texttt{dongt9@mail2.sysu.edu.cn}.}
\qquad Yupei Li$^2$\thanks{E-mail: \texttt{liyp58@mail2.sysu.edu.cn}.}
\qquad Wei Luo$^2$\thanks{E-mail: \texttt{luow23@mail.sysu.edu.cn}.}\\[4pt]
\normalsize $^1$School of Science, Sun Yat-sen University, Shenzhen 518107, China\\
\normalsize $^2$Department of Mathematics, Sun Yat-sen University, Guangzhou 510275, China}
\date{}

\begin{document}
\maketitle

\begin{abstract}
In this paper, we study the asymptotic behavior of solutions to the
stationary Navier--Stokes equations in dimensions $n\ge 4$
when the velocity at infinity is a nonzero constant. By using the
fundamental solution of the Oseen equations, we prove that the
perturbation decays at the rates $|x|^{-\frac{n-1}{2}}$, respectively. These rates are optimal when the integral
of the external force is nonzero. The proof
uses estimates of the Oseen fundamental
solution and Young's inequality. Uniform convergence to the
prescribed velocity at infinity is assumed explicitly, whereas
square integrability of the perturbation is proved from the equation.
\end{abstract}



\tableofcontents

\section{Introduction}\label{sec:introduction}

In this paper, we consider the steady-state Navier--Stokes equations
in the whole space and investigate the asymptotic behavior of
solutions at infinity:
\begin{equation}\label{eq:original}
\begin{cases}
-\Delta v+v\cdot\nabla v+\nabla p=f,&x \in\R^n,\\
\diver v=0, & x \in\R^n,
\end{cases}
\end{equation}
where $f$ is the external force, $v:\R^n\to\R^n$ is the velocity
and $p$ is the pressure. For simplicity, we assume that $f$ is smooth
and compactly supported. We are interested in the case
\begin{equation}\label{eq:background}
v(x)\longrightarrow v_\infty\ne0
\qquad\text{as }|x|\longrightarrow\infty.
\end{equation}
We mainly consider
$n\geq 4$.

The regularity of stationary Navier--Stokes equations in higher
dimensions has been studied by many authors; see
\cite{FR94,FR95,FR96,FR98,RF98}. Partial regularity results and local
regularity criteria are also important in the study of weak solutions;
see \cite{CKN,DS,Lin,Scheffer}. What we aim to study here is the
behavior of the velocity at large distances, under the prescribed
condition \eqref{eq:background}.

When $v_\infty=0$ and $n=3$, One open problem for \eqref{eq:original} is whether all smooth finite Dirichlet energy solutions vanishing at $\infty$ satisfy the natural asymptotics:
\begin{align*}
|u(x)|=\OO\left(|x|^{-1}\right),\qquad |x| \rightarrow \infty\ .
\end{align*}
Regarding this question, Korolev and \v{S}ver\'ak \cite{K1} first show that if
\begin{align*}
|u(x)|\leq \frac{\delta_0}{|x|},
\end{align*}
Then, the steady state has the asymptotic
\begin{align*}
u(x)=U^b(x)+\OO\left(|x|^{-\beta}\right)
\end{align*}
for $\beta\in(1,2)$, where $U^b$ is the Landau solution. Recently, Jia and \v{S}ver\'ak \cite{jia2026}
improved the above result and obtained a more precise formula.

Jia and \v{S}ver\'ak \cite{JS} also studied the
asymptotic behavior of solutions in dimensions four, five and six.
Under their hypotheses, they proved that
\[
v=G*f+
\begin{cases}
\OO\left(|x|^{-3}\log|x|\right),&n=4,\\
\OO\left(|x|^{-4}\right),&n=5,\\
\OO\left(|x|^{-5}\right),&n=6,
\end{cases}
\qquad |x|\to\infty,
\]
where $G$ is the fundamental solution of the Stokes equations.

When $v_\infty\ne0$, the corresponding linear equations are the
Oseen equations. Their fundamental solution has a different behavior
in the direction of the velocity at infinity. We refer to Galdi
\cite{Galdi} for the theory of the Stokes and Oseen equations.
Integral representations of the fundamental solution in arbitrary
dimensions can also be found in \cite{EK}.

By a rotation and a scaling of the space and velocity variables, we
may assume that $v_\infty=(1,0,\ldots,0)=e_1$. We use the same
letters for the transformed functions. Let $u=v-v_\infty$. Then
\eqref{eq:original} becomes
\begin{equation}\label{eq:NSintro}
\begin{cases}
-\Delta u+\partial_1u+u\cdot\nabla u+\nabla p=f,&x\in\R^n,\\
\diver u=0,&x\in\R^n.
\end{cases}
\end{equation}
The linear part of \eqref{eq:NSintro} is
\begin{equation}\label{eq:Oseen}
\begin{cases}
-\Delta u+\partial_1u+\nabla p=f,&x\in\R^n,\\
\diver u=0,&x\in \R^n.
\end{cases}
\end{equation}
We denote its fundamental velocity tensor by $E$. Using
$\diver u=0$, the representation formula for \eqref{eq:NSintro} is
\begin{equation}\label{eq:representation-intro}
u_j=E_{ji}*f_i-\partial_\ell E_{ji}*(u_i u_\ell).
\end{equation}
Here and below, repeated indices are summed from $1$ to $n$.

Concerning this problem for $n=3$, Galdi \cite{Galdi} derived a rough estimate as
\begin{align*}
u(x)=mE(x)+\OO\left(|x|^{-3/2+\epsilon}\right),
\end{align*}
because three dimensions is the critical dimension for the Oseen asymptotic expansion.

In this paper, we focus on the higher-dimensional case.
Since the decay rates are governed by the behavior of the Oseen kernel $E$ along the direction $e_1$, 
we have,  for sufficiently large $|x|$,
\[
\left|D^kE(x)\right|\le
C\bigl[|x|\left(1+|x|-x_1\right)\bigr]^{-(n+k-1)/2}.
\]
After integration in the angular variables, this gives
\[
\int_{B_R}|\nabla E(x)|\dd x\le CR^{1/2},
\quad
\nabla E\in L^m(\R^n),\quad
\frac{n+1}{n}<m<\frac n{n-1}.
\]
The latter estimate and Young's inequality allow us to prove that
$u\in L^2(\R^n)$. We can then estimate the nonlinear term in
\eqref{eq:representation-intro} and obtain the optimal decay rate.

Our main result is the following theorem.

\begin{theorem}\label{thm:main}
Let $n \geq 4$ and $f\in C_c^\infty(\R^n)$.
Let $u\in\dot H^1(\R^n)\hookrightarrow L^{2n/(n-2)}(\R^n)$
be a weak solution of \eqref{eq:NSintro}. Suppose that
\begin{equation}\label{eq:uniform}
\lim_{R\to\infty}\esssup_{|x|>R}|u(x)|=0.
\end{equation}
Then $u\in L^2(\R^n)$ and $u$ has the following asymptotic behavior 
\begin{equation}\label{eq:velocity-rate}
|u(x)|=\OO\left(|x|^{-\frac{n-1}{2}}\right)
\qquad |x|\to\infty.
\end{equation}
If $\int_{\R^n}f(y)\dd y\ne0$, the decay rates in
\eqref{eq:velocity-rate} are optimal.
\end{theorem}

\begin{remark}
The method developed in this paper may also be extended to obtain decay estimates for higher-order derivatives of the velocity field. In particular, the estimates for the derivatives of the Oseen fundamental solution suggest that
\begin{align*}
\left|D^k u(x)\right|=O\left(|x|^{-\frac{n+k-1}{2}}\right),
\qquad k\geq 1.
\end{align*}
\end{remark}

\begin{remark}
We also prove a more precise asymptotic expansion in
Proposition~\ref{prop:expansion}. The optimality in
Theorem~\ref{thm:main} follows from an explicit limit along the
direction $e_1$.
\end{remark}

This paper is organized as follows. In Section~2, we establish
estimates for the fundamental solution of the Oseen equations and
prove the  square integrability of $u$.
In Section~3, we prove Theorem~\ref{thm:main}, obtain the asymptotic
expansion and show that the decay rates are optimal.

\section{Fundamental Solution and Convolution Estimates}\label{sec:kernel}
The first lemma is the representation of the fundamental solution of the Oseen equation.
\begin{lemma}\label{lem:kernel}
For $n\geq 4$, the fundamental solution of \eqref{eq:Oseen} is
\begin{equation}\label{eq:heat-E}
\begin{split}
E_{ij}(x)=&\delta_{ij}\int_0^\infty
\frac{\exp(-|x-te_1|^2/(4t))}{(4\pi t)^{n/2}}\dd t\\
&+\partial_i\partial_j\int_0^\infty\int_t^\infty
\frac{\exp(-|x-te_1|^2/(4\tau))}{(4\pi\tau)^{n/2}}
\dd\tau\dd t,~~~i,j=1,2,...,n.
\end{split}
\end{equation}
For every nonnegative integer $k$,
\begin{equation}\label{eq:kernel-bound}
\left|D^kE(x)\right|\le C
\begin{cases}
|x|^{2-n-k},&0<|x|\le1,\\
\bigl[|x|(1+|x|-x_1)\bigr]^{-(n+k-1)/2},&|x|\ge1.
\end{cases}
\end{equation}
Here $D^k$ denotes any spatial derivative of order $k$.
\end{lemma}

\begin{proof}
We first consider the equation for the fundamental solution of \eqref{eq:Oseen}. By using the
Fourier transform, we obtain that
\begin{equation}\label{eq:multiplier}
\widehat E_{ij}(\xi)=
\frac{\delta_{ij}-\xi_i\xi_j/|\xi|^2}{|\xi|^2+\mathrm i\xi_1},
\qquad \xi\ne0, \qquad i,j=1,2,...,n,
\end{equation}
which proves \eqref{eq:heat-E}.

Next, direct derivative estimates imply
\[
\begin{split}
&\left|D^k\left[
\delta_{ij}\frac{e^{-|z|^2/(4t)}}{(4\pi t)^{n/2}}
+\int_t^\infty\partial_i\partial_j
\frac{e^{-|z|^2/(4\tau)}}{(4\pi\tau)^{n/2}}\dd\tau
\right]\right|\\
&\le Ct^{-(n+k)/2}e^{-|z|^2/(Ct)}
+C\int_t^\infty\tau^{-(n+k+2)/2}e^{-|z|^2/(C\tau)}\dd\tau
\le C\left(|z|+\sqrt t\right)^{-n-k}.
\end{split}
\]
Consequently,
\begin{equation}\label{eq:heat-bound}
|D^kE(x)|\le C\int_0^\infty
\left(|x-te_1|+\sqrt t\right)^{-n-k}\dd t.
\end{equation}
If $|x|\ge1$ and $x_1\le|x|/2$, then
\[
|x-te_1|^2\ge c(|x|+t)^2,
\]
which implies 
\begin{equation}
\left|D^kE(x)\right|\le C|x|^{1-n-k}\le C\bigl[|x|(1+|x|-x_1)\bigr]^{-(n+k-1)/2},
\end{equation}
since $1+|x|-x_1\approx|x|$. If $x_1>|x|/2$, split the time integral into
$[|x|/4,4|x|]$ and its complement. The complementary part is
again bounded by $C|x|^{1-n-k}$. On the middle interval,
$\sqrt t$ is comparable to $\sqrt{|x|}$, and
\[
|x-te_1|\ge c\bigl(|t-x_1|+|(x_2,\ldots,x_n)|\bigr).
\]
Integration in $t$ gives the bound
\[
C\left(|(x_2,\ldots,x_n)|+\sqrt{|x|}\right)^{1-n-k}.
\]
In this region,
\[
|(x_2,\ldots,x_n)|^2=(|x|-x_1)(|x|+x_1),
\]
so the last bound is the one in \eqref{eq:kernel-bound}. For $0<|x|\le1/2$, split \eqref{eq:heat-bound} at
$t=|x|^2/4$ and $t=2$. On the first interval use
$|x-te_1|\ge|x|/2$, on the second use $\sqrt t$, and on the
last use $|x-te_1|\ge t/2$. The sum is at most
$C|x|^{2-n-k}$. Smoothness on $1/2\le|x|\le1$ completes the proof.
\end{proof}

The following lemma gives the growth estimate of $E$ inside a bounded domain and the decay estimate at the far field.
\begin{lemma}\label{lem:norms}
For $R\ge2$,
\begin{equation}\label{eq:ball-norms}
\int_{B_R}|\nabla E(x)|\dd x\le C R^{1/2},
\qquad
\int_{B_R}|E(x)|\dd x\le CR\log(2+R).
\end{equation}
If $k\ge0$, $1\le m<\infty$ and $m>(n+1)/(n+k-1)$, then
\begin{equation}\label{eq:tail}
\left\|D^kE\right\|_{L^m(\{|x|>R\})}
\le C R^{-(n+k-1)/2+(n+1)/(2m)}.
\end{equation}
In particular,
\begin{equation}\label{eq:global-gradient}
\nabla E\in L^m(\R^n),\qquad
\frac{n+1}{n}<m<\frac n{n-1},
\end{equation}
and
\begin{equation}\label{eq:force-integrability}
E*f\in L^m(\R^n),\qquad m>\frac{n+1}{n-1}.
\end{equation}
\end{lemma}

\begin{proof}
For $R\ge2$ and $m>0$, we first consider the following angular integral, the change of variables
$t=R(1-\cos\theta)$ gives
\[
\begin{split}
\int_0^\pi\left(1+R(1-\cos\theta)\right)^{-m}\sin^{n-2}\theta\dd\theta&=R^{-(n-2)}\int_0^{2R}
(1+t)^{-m}[t(2R-t)]^{(n-3)/2}\dd t\\
&\le C
\begin{cases}
R^{-m},&m<(n-1)/2,\\
R^{-(n-1)/2}\log(2+R),&m=(n-1)/2,\\
R^{-(n-1)/2},&m>(n-1)/2.
\end{cases}
\end{split}
\]
To obtain the last inequality, split the integral at $t=R$.
On $0<t<R$, we have
\begin{align*}
I_1(R)&=R^{-(n-2)}\int_0^{R}
(1+t)^{-m}[t(2R-t)]^{(n-3)/2}\dd t\\
& \leq CR^{-(n-1)/2}\int_0^R(1+t)^{-m}t^{(n-3)/2}\dd t \\
& \leq CR^{-(n-1)/2}\int_0^1(1+t)^{-m}t^{(n-3)/2}\dd t+CR^{-(n-1)/2}\int_1^R(1+t)^{-m}t^{(n-3)/2}\dd t\\
& \leq C
\begin{cases}
R^{-m},&m<(n-1)/2,\\
R^{-(n-1)/2}\log(2+R),&m=(n-1)/2,\\
R^{-(n-1)/2},&m>(n-1)/2.
\end{cases}
\end{align*}

On $R<t<2R$, we obtain that
\begin{align*}
I_2(R)&=R^{-(n-2)}\int_R^{2R}
(1+t)^{-m}[t(2R-t)]^{(n-3)/2}\dd t\\
&\leq CR^{-(n-2)-m+(n-3)/2}\int_R^{2R}
(2R-t)^{(n-3)/2}\dd t\leq CR^{-m}.
\end{align*}
Next, together with \eqref{eq:kernel-bound}, the angular estimate bounds
the radial integrands for $|\nabla E|$ and $|E|$ by $Ct^{-1/2}$
and $C\log(2+t)$, respectively, for $t>1$.
The singularities at the origin are integrable in both cases.
This proves \eqref{eq:ball-norms}. The same calculation gives
\[
\int_{|x|>R}|D^kE(x)|^m\dd x
\le C\int_R^\infty
 t^{(n-1)/2-(n+k-1)m/2}\dd t
\le C R^{(n+1)/2-(n+k-1)m/2},
\]
which proves \eqref{eq:tail}.

Near the origin, $|\nabla E(x)|\le C|x|^{1-n}$, and hence
$\nabla E\in L^m(B_1)$ for $m<n/(n-1)$.
Combining this with \eqref{eq:kernel-bound} proves \eqref{eq:global-gradient}.
For \eqref{eq:force-integrability}, split $E$ into its part on $B_1$
and its complement. The first part is integrable by \eqref{eq:ball-norms} and its convolution
with $f$ is bounded and compactly supported. The second belongs
to $L^m$ in the stated range, so Young's inequality applies the desired result.
\end{proof}

The following lemma ensures that the solution $u$ belongs to $L^2(\R^n)$.
\begin{lemma}\label{lem:L2}
Under the hypotheses of Theorem~\ref{thm:main}, we have
$u\in L^2(\R^n)$.
\end{lemma}

\begin{proof}
We apply Young's inequality to \eqref{eq:representation-intro}, using
\eqref{eq:global-gradient} and \eqref{eq:force-integrability}.
We give the exponents explicitly for each dimension.

If $n=4$, then $u\in L^4$ and $\nabla E\in L^{14/11}$.
A bootstrap argument based on Young's inequality then gives successively
\[
u\in L^{7/2},\qquad u\in L^{14/5},\qquad u\in L^2.
\]
Moreover, the convolution term involving the external force belongs to each of these spaces.

If $n=5$, then $u\in L^{10/3}$ and
$\nabla E\in L^{60/49}$. Young's inequality first gives
$u\in L^{12/5}$ and then $u\in L^{20/13}$.Interpolating $L^{20/13}$ with
$L^{10/3}$ gives $u\in L^2$.

If $n\geq 6$, then $u\in L^{2n/(n-2)}$. Choose for example $\frac{1}{n+1}<\delta<\frac{1}{n}$,
$m=\frac{1}{1-\delta}$ and $a=1-\frac{2}{n}-\delta$, then $\frac{1}{2}<a<\frac{n-1}{n+1}$.
Since $\nabla E\in L^{m}$, Young's inequality gives $u\in L^{\frac{1}{a}}$.
Interpolation with $L^{2n/(n-2)}$ yields $u\in L^2$.
All kernel exponents are strictly inside the interval in
\eqref{eq:global-gradient}. 
\end{proof}
\section{Proof of the Main Theorem}\label{sec:proof}

\begin{proof}[Proof of Theorem~\ref{thm:main}]
We use representative \eqref{eq:representation-intro} and $u\in L^2(\R^n)$ below. For large $|x|$, we divide the nonlinear convolution into three
parts. On $|x-y|<1$, the local integrability of $\nabla E$ gives
\[
\int_{|x-y|<1}|\nabla E(x-y)||u(y)|^2\dd y
\le C\left(\sup_{|y|>|x|/2}|u(y)|\right)^2.
\]
On $1\le|x-y|<|x|/2$, we use Cauchy--Schwarz inequality and  \eqref{eq:tail} to obtain
\[
\begin{split}
\int_{1\le|x-y|<|x|/2}|\nabla E(x-y)||u(y)|^2\dd y
&\le\sup_{|y|>|x|/2}|u(y)|\,
\|\nabla E\|_{L^2(\{|z|\ge1\})}
\left(\int_{|y|>|x|/2}|u(y)|^2\dd y\right)^{1/2}\\
&\le C\sup_{|y|>|x|/2}|u(y)|\,
\left(\int_{|y|>|x|/2}|u(y)|^2\dd y\right)^{1/2}.
\end{split}
\]
On $|x-y|\ge|x|/2$, the pointwise estimate in
\eqref{eq:kernel-bound} gives
\[
\int_{|x-y|\ge|x|/2}|\nabla E(x-y)||u(y)|^2\dd y
\le C|x|^{-n/2}\|u\|_{L^2}^2.
\]
Since $f$ is compactly supported, $E*f=\OO\left(|x|^{-(n-1)/2}\right)$.
Thus, for large $R$, \eqref{eq:representation-intro} implies
\begin{equation}\label{eq:direct-iteration}
\begin{split}
\sup_{|x|>2R}|u(x)|\le CR^{-(n-1)/2}+C\left[\sup_{|y|>R}|u(y)|+
\left(\int_{|y|>R}|u(y)|^2\dd y\right)^{1/2}\right]
\sup_{|y|>R}|u(y)|.
\end{split}
\end{equation}
Fix $R$ sufficiently large that the coefficient
is at most $2^{-(n+1)/2}$ for this and all
larger radii. Iterating \eqref{eq:direct-iteration} gives
\[
\begin{split}
\sup_{|x|>2^kR}|u(x)|
\le C\left(2^kR\right)^{-(n-1)/2}\sum_{j=0}^{k-1}2^{-j} +2^{-k(n+1)/2}\sup_{|x|>R}|u(x)|
\le C\left(2^kR\right)^{-(n-1)/2}.
\end{split}
\]
By monotonicity, we obtain
\begin{equation}\label{eq:radial-rate}
|u(x)|\le C|x|^{-(n-1)/2}.
\end{equation}
This is \eqref{eq:velocity-rate}. To estimate the remainder, we split the convolution into two parts.
On $|x-y|<|x|/2$, \eqref{eq:ball-norms} and
\eqref{eq:radial-rate} give 
\begin{equation}\label{eq:near-nonlinear}
\begin{split}
\int_{|x-y|<|x|/2}|\nabla E(x-y)||u(y)|^2\dd y
&\le C|x|^{-(n-1)}\int_{|z|<|x|/2}|\nabla E(z)|\dd z\\
&\le C|x|^{-n+3/2}=\oo\left(|x|^{-n/2}\right),
\end{split}
\end{equation}
since $n>3$. On $|x-y|\ge|x|/2$, the pointwise estimate in
\eqref{eq:kernel-bound} gives
\[
\int_{|x-y|\ge|x|/2}|\nabla E(x-y)||u(y)|^2\dd y
\le C|x|^{-n/2}\|u\|_{L^2}^2.
\]
Therefore
\begin{equation}\label{eq:remainder-general}
u_j(x)-(E*f)_j(x)=\OO\left(|x|^{-n/2}\right).
\end{equation}
The dimension-wise form of this remainder is stated in
Proposition~\ref{prop:expansion} below.
The optimality assertion follows from
Proposition~\ref{prop:optimality} below.
\end{proof}

\begin{proposition}\label{prop:expansion}
Under the hypotheses of Theorem~\ref{thm:main}, we have
\begin{equation}\label{eq:nonlinear-rate}
u_j(x)=\int_{\R^n}E_{ji}(x-y)f_i(y)\dd y+\OO\left(|x|^{-n/2}\right).
\end{equation}
More precisely,
\begin{equation}\label{eq:expansion}
\begin{split}
u_j(x)=E_{ji}(x)\int_{\R^n}f_i(y)\dd y -\partial_\ell E_{ji}(x)\left(
\int_{\R^n}y_\ell f_i(y)\dd y+
\int_{\R^n}u_i(y)u_\ell(y)\dd y\right)
+\oo\left(|x|^{-n/2}\right).
\end{split}
\end{equation}
All the integrals in this formula are absolutely convergent.
\end{proposition}

\begin{proof}
Since $f$ is compactly supported, Taylor's formula and
\eqref{eq:kernel-bound} with $k=2$ give
\begin{equation}\label{eq:force-expansion}
\begin{split}
(E*f)_j(x)= E_{ji}(x)\int_{\R^n}f_i(y)\dd y -\partial_\ell E_{ji}(x)\int_{\R^n}y_\ell f_i(y)\dd y
+\OO\left(|x|^{-(n+1)/2}\right).
\end{split}
\end{equation}
We next show that
\begin{equation}\label{eq:stress-expansion}
\begin{split}
\int_{\R^n}\left[\partial_\ell E_{ji}(x-y)-\partial_\ell E_{ji}(x)\right] u_i(y)u_\ell(y)\dd y
=\oo\left(|x|^{-n/2}\right).
\end{split}
\end{equation}
Fix $R>0$ and let $|x|>2R$. we divide the left integral into three parts. On $|y|\le R$, the mean value
theorem and \eqref{eq:kernel-bound} give
\[
|\partial_\ell E_{ji}(x-y)-\partial_\ell E_{ji}(x)|
\le CR|x|^{-(n+1)/2}.
\]
Then, we have
\begin{align*}
\int_{|y|\le R}[\partial_\ell E_{ji}(x-y)-\partial_\ell E_{ji}(x)]u_i(y)u_\ell(y)\dd y
\leq CR|x|^{-(n+1)/2}\|u\|_{L^2}^2.
\end{align*}
On $|y|>R$ and $|x-y|\ge|x|/2$, both kernel values are at most
$C|x|^{-n/2}$. Thus,
\begin{align*}
\int_{|y|>R, \,|x-y|\ge|x|/2}[\partial_\ell E_{ji}(x-y)-\partial_\ell E_{ji}(x)]u_i(y)u_\ell(y)\dd y
\leq C|x|^{-n/2}\int_{|y|>R}|u(y)|^2\dd y.
\end{align*}
On $|x-y|<|x|/2$, we have by \eqref{eq:near-nonlinear} that
\begin{align*}
&\int_{|y|>R,\, |x-y|\leq|x|/2}[\partial_\ell E_{ji}(x-y)-\partial_\ell E_{ji}(x)]u_i(y)u_\ell(y)\dd y\\
&\leq \int_{|x-y|<|x|/2}|\nabla E(x-y)||u(y)|^2\dd y +C|x|^{-n/2}\int_{|y|>R}|u(y)|^2\dd y\\
&\leq \oo\left(|x|^{-n/2}\right)+ C|x|^{-n/2}\int_{|y|>R}|u(y)|^2\dd y.
\end{align*}
It follows that
\[
\begin{split}
\limsup_{|x|\to\infty}|x|^{n/2}
\bigg|\int_{\R^n}
[\partial_\ell E_{ji}(x-y)-\partial_\ell E_{ji}(x)]
 u_i(y)u_\ell(y)\dd y\bigg|\le C\int_{|y|>R}|u(y)|^2\dd y.
\end{split}
\]
Letting $R\to\infty$ proves \eqref{eq:stress-expansion}.
Combining it with \eqref{eq:representation-intro} and
\eqref{eq:force-expansion} proves \eqref{eq:expansion}.

\end{proof}

\begin{proposition}\label{prop:optimality}
Under the hypotheses of Theorem~\ref{thm:main}, we have
\begin{equation}\label{eq:axis-limit}
\lim_{t\to\infty}t^{(n-1)/2}u_j(te_1)
=\frac1{(4\pi)^{(n-1)/2}}
\begin{cases}
\displaystyle\int_{\R^n}f_1(y)\dd y,&j=1,\\[6pt]
\displaystyle\frac{n-2}{n-1}\int_{\R^n}f_j(y)\dd y,
&j=2,\ldots,n.
\end{cases}
\end{equation}
Consequently, if $\int_{\R^n}f(y)\dd y\ne0$, there are
$c>0$ and $T>0$ such that
\begin{equation}\label{eq:lower-bound}
|u(te_1)|\ge ct^{-(n-1)/2},\qquad t>T.
\end{equation}
\end{proposition}

\begin{proof}
We first compute the limit of $E$ along $e_1$.
Taking the trace in \eqref{eq:multiplier}, 
we obtain
\begin{align}\label{eq1}
\frac{\tr E(x)}{n-1}
&=\int_0^\infty\frac{e^{-|x-te_1|^2/(4t)}}{(4\pi t)^{n/2}}\dd t\notag \\
&=(4\pi)^{-n/2}e^{x_1/2}\int_0^\infty
 t^{-n/2}e^{-|x|^2/(4t)-t/4}\dd t\notag \\
&=\frac{e^{x_1/2}}{(2\pi)^{n/2}}
(2|x|)^{1-n/2}K_{n/2-1}(|x|/2),
\end{align}
where K is the modified Bessel functions of the second kind. See
\cite{DLMF} for the Bessel identities used in this proof.
Since
\[
\frac{\mathrm i\xi_1}{|\xi|^2(|\xi|^2+\mathrm i\xi_1)}
=\frac1{|\xi|^2}-\frac1{|\xi|^2+\mathrm i\xi_1},
\]
we have 
\begin{align*}
\widehat E_{11}(\xi)&=
\frac{1-\xi_1^2/|\xi|^2}{|\xi|^2+\mathrm i\xi_1}=\frac{1-i\xi_1}{|\xi|^2+\mathrm i\xi_1}+\frac{i\xi_1}{|\xi|^2},
\end{align*}
which implies
\begin{equation}\label{eq:E11-identity}
E_{11}(x)=\frac{\tr E(x)-\partial_1\tr E(x)}{n-1}
+\frac{x_1}{n\omega_n|x|^{-n}}.
\end{equation}
The large-argument expansion of $K$ in \eqref{eq1}, together
with its derivative recurrence, gives
\[
\begin{split}
\frac{\tr E(te_1)}{n-1}
=\frac{t^{-(n-1)/2}}{(4\pi)^{(n-1)/2}}
\left(1+\OO\left(t^{-1}\right)\right),\qquad \frac{\partial_1\tr E(te_1)}{n-1}
=\OO\left(t^{-(n+1)/2}\right).
\end{split}
\]
It follows that
\[
\lim_{t\to\infty}t^{(n-1)/2}E_{11}(te_1)
=(4\pi)^{-(n-1)/2}.
\]
By rotations and reflections in the transverse variables, we may assume that
$E_{ij}(te_1)=0$ for $i\ne j$, and
$E_{22}(te_1)=\cdots=E_{nn}(te_1)$.
The trace identity then gives
\[
\lim_{t\to\infty}t^{(n-1)/2}E_{jj}(te_1)
=\frac{n-2}{n-1}(4\pi)^{-(n-1)/2},\qquad 2\le j\le n.
\]
By \eqref{eq:remainder-general} and \eqref{eq:force-expansion} ,
\[
u_j(x)=E_{ji}(x)\int_{\R^n}f_i(y)\dd y
+\OO\left(|x|^{-n/2}\right).
\]
Since $n/2>(n-1)/2$, the preceding limits prove
\eqref{eq:axis-limit}. If the integral of $f$ is nonzero, at least
one component of the limit in \eqref{eq:axis-limit} is nonzero.
This proves \eqref{eq:lower-bound}. In particular, neither
$u=\oo\left(|x|^{-(n-1)/2}\right)$ nor
$u=\OO\left(|x|^{-(n-1)/2-\varepsilon}\right)$, for any $\varepsilon>0$,
can hold uniformly in direction. This completes the optimality
assertion in Theorem~\ref{thm:main}.
\end{proof}

\begin{corollary}\label{cor:cancellation}
Under the hypotheses of Theorem~\ref{thm:main}, if
$\int_{\R^n}f(y)\dd y=0$, then
\[
|u(x)|=\OO\left(|x|^{-n/2}\right).
\]
If, in addition,
\[
\int_{\R^n}y_\ell f_i(y)\dd y+
\int_{\R^n}u_i(y)u_\ell(y)\dd y=0,
\qquad 1\le i,\ell\le n,
\]
then $u(x)=\oo\left(|x|^{-n/2}\right)$.
\end{corollary}

\begin{proof}
Both assertions follow directly from \eqref {eq:nonlinear-rate} and \eqref{eq:expansion} .

\end{proof}

Although the angular dependence of $E$ is used in computing its norms, we have
not proved the stronger velocity estimate
\[
|u(x)|\le C\bigl[|x|(1+|x|-x_1)\bigr]^{-(n-1)/2}.
\]
That estimate requires control of the nonlinear convolution with
the angular weights retained. 

It is worth noting that our method cannot be directly extended to the three-dimensional case due to the critical behavior of the Oseen fundamental solution. More precisely, in three dimensions, the integrability properties of the gradient of the Oseen kernel are insufficient to establish $u\in L^2(\mathbb R^3$) via Young's inequality, which is a crucial step in our proof. Consequently, the estimates for the nonlinear convolution term cannot be closed using the same argument. Therefore, the three-dimensional case requires more delicate estimates that exploit the anisotropic decay of the Oseen kernel.
\section*{Acknowledgments}
\sloppy
This work was partially supported by the National Key R\&D Program
of China (No. 2021YFA1002100) and the National Natural Science
Foundation of China (Nos. 12471233).

\section*{Data Availability Statement}
Data sharing is not applicable to this article as no datasets were generated or analysed during
the current study.

\section*{Conflict of Interest}
On behalf of all authors, the corresponding author states that there are no competing inter-
ests. All authors read and approved the final manuscript.


\addcontentsline{toc}{section}{\refname}
\begin{thebibliography}{99}

\bibitem{CKN}
L.~Caffarelli, R.~Kohn, and L.~Nirenberg.
Partial regularity of suitable weak solutions of the Navier--Stokes
equations.
\emph{Comm. Pure Appl. Math.} \textbf{35} (1982), no.~6, 771--831.

\bibitem{DS}
H.~Dong and R.~M.~Strain.
On partial regularity of steady-state solutions to the 6D
Navier--Stokes equations.
\emph{Indiana Univ. Math. J.} \textbf{61} (2012), no.~6, 2211--2229.

\bibitem{EK}
T.~Eiter and M.~Kyed.
Estimates of time-periodic fundamental solutions to the linearized
Navier--Stokes equations.
\emph{J. Math. Fluid Mech.} \textbf{20} (2018), 517--529.
\href{https://doi.org/10.1007/s00021-017-0332-7}{doi:10.1007/s00021-017-0332-7}.

\bibitem{FR94}
J.~Frehse and M.~R\r{u}\v{z}i\v{c}ka.
On the regularity of the stationary Navier--Stokes equations.
\emph{Ann. Scuola Norm. Sup. Pisa Cl. Sci. (4)}
\textbf{21} (1994), no.~1, 63--95.

\bibitem{FR95}
J.~Frehse and M.~R\r{u}\v{z}i\v{c}ka.
Existence of regular solutions to the stationary Navier--Stokes equations.
\emph{Math. Ann.} \textbf{302} (1995), no.~4, 699--717.

\bibitem{FR96}
J.~Frehse and M.~R\r{u}\v{z}i\v{c}ka.
Existence of regular solutions to the steady Navier--Stokes equations
in bounded six-dimensional domains.
\emph{Ann. Scuola Norm. Sup. Pisa Cl. Sci. (4)}
\textbf{23} (1996), no.~4, 701--719.

\bibitem{FR98}
J.~Frehse and M.~R\r{u}\v{z}i\v{c}ka.
A new regularity criterion for steady Navier--Stokes equations.
\emph{Differential Integral Equations}
\textbf{11} (1998), no.~2, 361--368.

\bibitem{Galdi}
G.~P.~Galdi.
\emph{An Introduction to the Mathematical Theory of the Navier--Stokes
Equations: Steady-State Problems}.
Second edition, Springer Monographs in Mathematics,
Springer, New York, 2011.
\href{https://doi.org/10.1007/978-0-387-09620-9}{doi:10.1007/978-0-387-09620-9}.

\bibitem{JS}
H.~Jia and V.~\v{S}ver\'ak.
Asymptotics of stationary Navier Stokes equations in higher dimensions.
\emph{Acta Math. Sin. (Engl. Ser.)}
\textbf{34} (2018), no.~4, 598--611.
\href{https://doi.org/10.1007/s10114-017-7397-3}{doi:10.1007/s10114-017-7397-3}.

\bibitem{Lin}
F.~Lin.
A new proof of the Caffarelli--Kohn--Nirenberg theorem.
\emph{Comm. Pure Appl. Math.} \textbf{51} (1998), no.~3, 241--257.

\bibitem{DLMF}
NIST Digital Library of Mathematical Functions.
Chapter~10, especially Sections~10.29, 10.32, and 10.40.
\url{https://dlmf.nist.gov/10}.
Accessed October 15, 2026.

\bibitem{RF98}
M.~R\r{u}\v{z}i\v{c}ka and J.~Frehse.
Regularity for steady solutions of the Navier--Stokes equations.
In \emph{Theory of the Navier--Stokes Equations},
Ser. Adv. Math. Appl. Sci., vol.~47,
World Scientific, River Edge, NJ, 1998, pp.~159--178.

\bibitem{Scheffer}
V.~Scheffer.
Partial regularity of solutions to the Navier--Stokes equations.
\emph{Pacific J. Math.} \textbf{66} (1976), no.~2, 535--552.

\bibitem{jia2026}
Jia H, Šverák V. Refined asymptotics of the steady Navier Stokes equation around small Landau solutions[J]. arXiv preprint arXiv:2605.24200, 2026.
\bibitem{K1}
Korolev A, Šverák V. On the large-distance asymptotics of steady state solutions of the Navier–Stokes equations in 3D exterior domains[C]//Annales de l'IHP Analyse non linéaire. 2011, 28(2): 303-313.

\end{thebibliography}
\end{document}